\documentclass[11pt,reqno]{amsart}
\usepackage{presets}
\usepackage{libertinus-type1}
\usepackage{libertinust1math}

\title{Contact foliations without compact leaves}
\author{Douglas Finamore}
\date{29th December 2026}

\makeatletter
\@for\@tempa:=prp,lem,cor,clm,cjt,dfn,exm,qst,prb,ntt,rmk,prf\do{%
  \edef\@tempb{\noexpand\AddToHook{env/\@tempa/begin}{\noexpand\crefalias{thm}{\@tempa}}}\@tempb}
\makeatother

\begin{document}
\begin{abstract}
    We construct an explicit family of parabolic \(2\)-contact structures on the \(4\)-torus whose contact foliations have no compact leaf, thus providing a counterexample to the strong generalised Weinstein conjecture in the class of \(q\)-contact structures.
    We also give counterexamples in every dimension \(2n+q\) with \(n \geq 1\) and \(q \geq 2\), which can be taken to be simply connected when \(n \geq 4\).
\end{abstract}

\maketitle

\section{Introduction}
    \label{sec:intro}
    The Weinstein conjecture states that every Reeb vector field on a closed contact manifold has at least one closed (i.e.\ periodic) orbit.
It was first formulated by Alan Weinstein in 1979 \cite{weinstein_hypotheses_1979}, and has since become a central question in contact geometry and dynamics.
While still open in general, the conjecture is known to hold in several cases, including all closed \(3\)-manifolds \cite{taubes_seibergwitten_2007,hutchings_taubess_2009}, all overtwisted contact structures \cite{albers_weinstein_2009,borman_existence_2015}, and contact manifolds of dimension at least \(5\) that admit a supporting open book decomposition with subcritical pages \cite[Section~1 and Theorem~2.1]{dorner_open_2014}.

The fields of contact geometry and dynamics have been enlarged over the years to accommodate the study of more general contact-type structures of higher codimension.
Examples include multicontact structures \cite{vitagliano_l-algebras_2015}, pluricontact structures \cite{apostolov_toric_2020,choi_privileged_2019}, \(k\)-contact structures \cite{gaset_contact_2020,gaset_k-contact_2021}, \(q\)-contact structures \cite{almeida_contact_2018,almeida_generalized_2024,finamore_thesis_2023} and the far more general \(f\)-structures \cite{yano_structure_1982}.
These structures are all related, but not all of them are hierarchically organised.
On one hand, \(q\)-contact structures are the particular case of \(k\)-contact structures in which the differentials of the defining \(1\)-forms all have the same kernel (cf.\ \cite[Proposition~2.15]{de_lucas_foundations_2025}).
Both \(k\)-contact and pluricontact structures define multicontact distributions \cite[Section~3]{de_lucas_foundations_2025}, and \(q\)-contact structures are also pluricontact \cite[Section~3.2.2]{almeida_contact_2018}.
On the other hand, the \(k\)-contact and pluricontact conditions do not imply one another: the canonical \(k\)-contact structure of \cite[Example~3.7]{gaset_contact_2020} is not pluricontact when \(k \geq 2\), and the distribution in the proof of \cite[Theorem~3.13]{de_lucas_foundations_2025} is pluricontact, but not \(k\)-contact.

Every \(k\)-contact structure has \(k\) pairwise commuting Reeb fields \cite[Theorem~3.5]{gaset_contact_2020}, which by the Frobenius Theorem are tangent to a \(k\)-dimensional foliation.
This foliation can be thought of as a generalisation of the flow of the Reeb field.
Thus, for \(k\)-contact structures on closed manifolds, one can ask Weinstein-type questions, namely whether any of the leaves of the underlying foliation are closed submanifolds, or at least whether they contain periodic directions.
The first case is what we call the Strong Generalised Weinstein Conjecture (SGWC), while the second is called the Weak Generalised Weinstein Conjecture (WGWC).
These were originally introduced in \cite{finamore_contact_2023} (see also \cite{finamore_thesis_2023}), in the context of \(q\)-contact structures.
We currently know the SGWC holds for quasiconformal (and, in particular, isometric) contact foliations \cite[Theorem~B]{finamore_quasiconformal_2025}, as well as for Anosov contact actions \cite{finamore_contact_2023}.
The WGWC holds for every uniform overtwisted contact foliation on a closed manifold, as well as closed manifolds supporting compatible toric actions \cite{finamore_thesis_2023}.

In \cite[Example~4.6]{de_lucas_foundations_2025}, the authors construct a \(k\)-contact structure on the \(4\)-torus \(\T^4\), with \(k = 2\), whose foliation has no compact leaves.
This foliation is linear, hence Riemannian, while every Riemannian foliation arising from a \(q\)-contact structure on a closed manifold has a compact leaf \cite[Theorem~A]{finamore_contact_2023}, so that their example does not settle the SGWC for \(q\)-contact structures.
In these notes, based on their construction, we present an explicit two-parameter family of uniform \(q\)-contact structures on \(\T^4\), with \(q = 2\), whose contact actions are parabolic (that is, unipotent on the contact distribution) and have no compact orbits, thus providing a counterexample to the SGWC in this smaller, more restrictive class.

\begin{thma}\label{thma:four_torus}
    Consider \(\T^4 = \R^4/\Z^4\) with coordinates \((x, y, z, \theta)\), and let \(\alpha, \beta \in \R\).
    The \(1\)-forms
    \[
    \begin{split}
        \lambda_1 &\coloneqq \cos(2\pi z) \diff x + \sin(2\pi z) \diff y + \bigl(\alpha\cos(2\pi z) + \beta\sin(2\pi z)\bigr) \diff\theta \\
        \lambda_2 &\coloneqq \lambda_1 + \diff\theta
    \end{split}
    \]
    define a uniform \(2\)-contact structure on \(\T^4\), whose contact foliation has no compact leaf if and only if \(1, \alpha, \beta\) are linearly independent over \(\Q\).
\end{thma}

This strengthens the result of \cite{de_lucas_foundations_2025}: there may be no compact leaves even in the uniform case, considered by Bolle \cite{bolle_condition_1996}, in which the differentials of the defining forms are all equal.
The foliations in this family still have infinitely many cylindrical leaves, and therefore satisfy the WGWC.
Based on this family, we then provide counterexamples in higher dimensions, including simply connected ones.

\begin{thma}\label{thma:higher_dimensions}
    Let \(n \geq 1\) and \(q \geq 2\).
    There is a uniform \(q\)-contact structure on \(\T^{n+q} \times S^n\) whose contact foliation has no compact leaf.
    If \(n \geq 4\), there is also a closed simply connected \(q\)-contact manifold of dimension \(2n+q\) whose contact foliation has no compact leaf.
    Both structures satisfy the WGWC.
\end{thma}

We prove \Cref{thma:four_torus} in \Cref{sec:counterexample} and \Cref{thma:higher_dimensions} in \Cref{sec:higher.dimensions}.
All of these examples belong to a class of \(q\)-contact structures on principal torus bundles for which the WGWC always holds.
If \(q \geq 2\), however, a generic structure in this class has no leaf with two independent periodic directions (cf.\ \Cref{thm:torus-fibred}) and, in particular, no compact leaf.
This shows that if some Weinstein-type statement holds for all contact foliations on closed manifolds, it should be the weak one.

\subsection{AI statement}
This manuscript was drafted and typeset by the author.
 LLMs were used to create the TikZ figures and to proofread the manuscript for language and review the mathematical arguments.
A few minor errors were identified in an earlier version of the proof of \Cref{thm:torus-fibred}, and the suggested corrections were incorporated into the proof.
All the ideas and arguments are, otherwise, my own.

\section{Preliminaries}
    \label{sec:preliminaries}
    We start by briefly recalling some basic concepts and facts about \(q\)-contact structures.
All the material in this section can be found in detail in \cite{finamore_thesis_2023,finamore_contact_2023,finamore_quasiconformal_2025}.

\begin{dfn}\label{dfn:q-contact}
    A \emph{\(q\)-contact structure} on a manifold \(M\) of dimension \(2n+q\) is a collection \(\vec{\lambda} = (\lambda_1, \ldots, \lambda_q)\) of \(q\) linearly independent \(1\)-forms, together with a splitting \(TM = \cR \oplus \xi\), such that the following conditions hold:
    \begin{enumerate}
        \item\label{itm:contact-distribution} \(\xi = \ker \lambda_1 \cap \cdots \cap \ker \lambda_q\);
        \item\label{itm:symplectic-bundle} \((\xi, \diff\lambda_i)\) is a symplectic vector bundle for each \(i = 1, \ldots, q\);
        \item\label{itm:reeb-distribution} \(\cR = \ker \diff\lambda_i \coloneqq \Set{X \in TM \given \diff\lambda_i(X, \cdot) \equiv 0}\) for each \(i = 1, \ldots, q\).
    \end{enumerate}
    We say \(\xi\) is the \emph{contact distribution} of the \(q\)-contact structure, and the common kernel \(\cR\) is its \emph{Reeb distribution}.
    We call \((M, \vec{\lambda})\) a \emph{\(q\)-contact manifold}.
    The \(q\)-contact structure is \emph{uniform} if \(\diff\lambda_1 = \cdots = \diff\lambda_q\).
\end{dfn}

The \emph{characteristic form} of the \(q\)-contact structure is the \(q\)-form \(\lambda \coloneqq \lambda_1 \wedge \cdots \wedge \lambda_q\).
Condition \ref{itm:symplectic-bundle} above implies that \(\lambda \wedge (\diff\lambda_i)^n\) is a volume form on \(M\) for each \(i = 1, \ldots, q\).
Thus every \(q\)-contact manifold is orientable.
When \(q=1\) we recover the usual notion of contact structure.

The Reeb distribution \(\cR\) is integrable.
In fact, one can show the existence of a spanning set of vector fields \(R_1, \ldots, R_q\) tangent to \(\cR\), called the \emph{Reeb vector fields} of \(\vec{\lambda}\), implicitly defined by the relations
\[
    \lambda_i(R_j) = \delta_{ij}, \quad \diff\lambda_i(R_j, \cdot) = 0, \quad i,j = 1, \ldots, q.
\]
Such fields are pairwise commuting, and thus define a locally free action \(F \colon \R^q \to \Diff(M)\) of the \(q\)-dimensional Euclidean space on \(M\), called the \emph{contact action}.
The orbits of this action are exactly the leaves of the integral foliation \(\cF\) of \(\cR\), which we call the \emph{contact foliation}.
Thus, \(\cF\) is a higher-dimensional analogue of the Reeb flows of contact geometry.

Since the action \(F\) is locally free, the isotropy subgroup \(\Gamma_p\) of any point \(p \in M\) is a discrete subgroup of \(\R^q\), i.e.\ a lattice \(\Gamma_p \approx \Z^l \subset \R^q\), where \(l = l(p)\) is the rank of \(\Gamma_p\).
Thus, every leaf of the contact foliation is diffeomorphic to a cylinder \(\R^{q-l} \times \T^l\), with \(0 \leq l \leq q\).
Therefore, one can transport the classical Weinstein conjecture for contact flows to this context in two different ways, leading to the following definitions.

\begin{dfn}\label{dfn:weinstein}
    Let \((M, \vec{\lambda})\) be a \(q\)-contact manifold with contact foliation \(\cF\).
    We say that \((M, \vec{\lambda})\) satisfies the \emph{Strong Generalised Weinstein Conjecture} (SGWC) if \(\cF\) has a compact leaf, i.e.\ a leaf diffeomorphic to a torus \(\T^q\).
    We say that \((M, \vec{\lambda})\) satisfies the \emph{Weak Generalised Weinstein Conjecture} (WGWC) if \(\cF\) is not a foliation by planes, i.e.\ there exists a leaf with a periodic direction.
\end{dfn}

On Riemannian manifolds, we know the SGWC holds for hyperbolic \(q\)-contact structures, i.e.\ those for which the contact action is Anosov \cite{finamore_contact_2023}.
It is also true for quasiconformal \(q\)-contact structures, i.e.\ those for which the transverse eccentricity function \(p \mapsto \sup_{t \in \R^q} \frac{\norm{\restr{\diff F^t(p)}{\xi}}}{\norm{\restr{\diff F^t(p)}{\xi}^{-1}}^{-1}} \) is uniformly bounded \cite{finamore_quasiconformal_2025}.
In particular, it holds for all contact actions by isometries \(F \colon \R^q \to \Isom(M, g)\) on a Riemannian manifold \((M, g)\).
The WGWC is known to hold for uniform overtwisted \(q\)-contact structures on closed manifolds \cite{finamore_thesis_2023}.

\section{The counterexample}
    \label{sec:counterexample}
    We exhibit a counterexample to the SGWC on \(\T^4\) by constructing a suitable \(2\)-contact structure with no closed leaves.
The idea is to lift the canonical contact form on \(\T^3\), which is invariant under translations in two of the coordinates, using an irrational flow, and then to take as second form the first one plus a volume form on the circle.
This gives us leaves which are closed in at least one direction, as the Weinstein conjecture holds on \(\T^3\) \cite{taubes_seibergwitten_2007}, while the irrationality of the flow prevents any leaf from closing up in two independent directions.

Consider the \(4\)-torus \(\T^4 = \R^4 / \Z^4\) with coordinates \((x, y, z, \theta)\), and real numbers \(\alpha, \beta \in \R\) such that \(1, \alpha, \beta\) are linearly independent over \(\Q\).
We define the following \(1\)-forms on \(\T^4\):
\begin{equation}\label{eq:definition_counterexample}
    \begin{split}
        \lambda_1 &\coloneqq \cos(2\pi z) \diff x + \sin(2\pi z) \diff y + \bigl(\alpha\cos(2\pi z) + \beta\sin(2\pi z)\bigr) \diff\theta, \\
        \lambda_2 &\coloneqq \lambda_1 + \diff\theta = \cos(2\pi z) \diff x + \sin(2\pi z) \diff y + \bigl(\alpha\cos(2\pi z) + \beta\sin(2\pi z) + 1\bigr) \diff\theta.
    \end{split}
\end{equation}
Write \(\eta \coloneqq -\sin(2\pi z) \diff x + \cos(2\pi z) \diff y + \bigl(\beta\cos(2\pi z) - \alpha\sin(2\pi z)\bigr) \diff\theta\).
A straightforward computation shows that
\begin{equation}\label{eq:exterior_derivatives}
    \begin{split}
        \diff\lambda_1 &= \diff\lambda_2 = 2\pi \diff z \wedge \eta, \\
        \diff\eta &= -2\pi \diff z \wedge \lambda_1.
    \end{split}
\end{equation}

For simplicity, we write \(S \coloneqq \sin(2\pi z)\) and \(C \coloneqq \cos(2\pi z)\).

\begin{prp}\label{prp:counterexample_structure}
    The pair \((\lambda_1, \lambda_2)\) defines a uniform \(2\)-contact structure on \(\T^4\) with contact distribution \(\xi \coloneqq \Span\Set{\partial_z, -S\partial_x + C\partial_y}\) and Reeb fields
    \[
        R_1 \coloneqq (C + \alpha)\partial_x + (S + \beta)\partial_y - \partial_\theta, \quad R_2 \coloneqq -\alpha\partial_x - \beta\partial_y + \partial_\theta.
    \]
\end{prp}

\begin{proof}
    The \(1\)-forms \(\diff z\) and \(\eta\) are pointwise linearly independent, so \(\diff z\wedge \eta\) is a nowhere vanishing decomposable \(2\)-form on \(\T^4\).
    Its kernel is thus
    \[
        \ker(\diff z\wedge \eta) \coloneqq \Set{X \given \iota_X(\diff z\wedge\eta) \equiv 0} = \ker \diff z \cap \ker \eta,
    \]
    a rank-\(2\) bundle.
    One checks that \(\ker \eta = \Span\Set{\partial_z, C\partial_x + S\partial_y, \partial_\theta - \alpha\partial_x - \beta\partial_y}\), so that
    \[
        \ker(\diff z\wedge \eta) = \Span\Set{C\partial_x + S\partial_y, \partial_\theta - \alpha\partial_x - \beta\partial_y}.
    \]
    Since \(\diff\lambda_1 = \diff\lambda_2 = 2\pi \diff z \wedge \eta\), we have \(\cR = \Span\Set{C\partial_x + S\partial_y, \partial_\theta - \alpha\partial_x - \beta\partial_y}\).
    Renormalising the fields so that the relations \(\lambda_i(R_j) = \delta_{ij}\) hold, we obtain the Reeb fields \(R_1\) and \(R_2\) as above.

    Similarly, the contact distribution is given by \(\xi = \ker \lambda_1 \cap \ker \lambda_2\).
    A direct computation gives \(\ker \lambda_1 = \Span\Set{-S\partial_x + C\partial_y, \partial_z, R_2}\) and \(\ker \lambda_2 = \Span\Set{-S\partial_x + C\partial_y, \partial_z, R_1}\).
    Thus \(\xi = \Span\Set{-S\partial_x + C\partial_y, \partial_z}\), and since \(\diff\lambda_1(\partial_z, -S\partial_x + C\partial_y) = \diff\lambda_2(\partial_z, -S\partial_x + C\partial_y) = 2\pi\) by \eqref{eq:exterior_derivatives}, we conclude that \((\xi, \diff\lambda_i)\) is a symplectic vector bundle for \(i = 1, 2\).
\end{proof}

For simplicity, let us write
\[
    X_1 \coloneqq C\partial_x + S\partial_y \quad \text{and} \quad X_2 \coloneqq -S\partial_x + C\partial_y,
\]
so that \(\cR = \Span\Set{X_1, R_2}\) and \(\xi = \Span\Set{X_2, \partial_z}\).
Note that \(R_1 = X_1 - R_2\) and that \((X_1, R_2, \partial_z, X_2)\) is a global frame for \(T\T^4\).
This frame is dual to the coframe \((\lambda_1, \diff\theta, \diff z, \eta)\), and makes explicit the splitting \(T\T^4 = \cR \oplus \xi\).

This \(2\)-contact structure is a lift of the canonical contact structure on \(\T^3\) along an irrational flow, in the following sense.
Consider \(\T^3 = \R^3/\Z^3\) with coordinates \((x, y, z)\) and the canonical contact form \(\lambda_0 = C\diff x + S\diff y\).
Its Reeb field is \(R_0 = C\partial_x + S\partial_y\), and its contact distribution is \(\xi_0 = \Span\Set{X_2, \partial_z}\).
The translation \(\tau(x, y, z) = (x + \alpha, y + \beta, z)\) is a strict contactomorphism of \((\T^3, \lambda_0)\), i.e.\ \(\tau^\ast \lambda_0 = \lambda_0\), as it acts only in the \((x, y)\)-directions and the coefficients of \(\lambda_0\) depend only on \(z\).
Thus, its mapping torus \(M_\tau \coloneqq (\T^3 \times \R) / {\sim}\), where \((p, \theta) \sim (\tau(p), \theta + 1)\), inherits \(1\)-forms \(\lambda_0\) and \(\diff\theta\) and fields \(R_0\) and \(\partial_\theta\) descending from \(\T^3 \times \R\).

The mapping from \(\R^4\) to \(\T^3 \times \R\) given by \((x,y,z,\theta) \mapsto ([x + \alpha\theta, y + \beta\theta, z], \theta)\) descends to a diffeomorphism \(\Phi \colon \T^4 \to M_\tau\).
Indeed, translations of the form \((x, y, z, \theta) \mapsto (x + m, y + k, z + l, \theta + n)\), with \(m, k, l, n \in \Z\), are mapped to translations of the form \((p, \theta) \mapsto (\tau^n(p), \theta + n)\), which are exactly the identifications in \(M_\tau\).
The same argument shows that the map \(([x',y',z'],\theta') \mapsto (x' - \alpha\theta', y' - \beta\theta', z', \theta')\) induces the inverse of \(\Phi\), so that \(\Phi\) is indeed a diffeomorphism.

With \(x' = x + \alpha\theta\) and \(y' = y + \beta\theta\), we have \(\diff x' = \diff x + \alpha \diff\theta\) and \(\diff y' = \diff y + \beta \diff\theta\), so that
\[
    \Phi^\ast \lambda_0 = C\diff x' + S\diff y' = C(\diff x + \alpha \diff\theta) + S(\diff y + \beta \diff\theta) = \lambda_1,
\]
and \(\Phi^\ast \diff\theta = \diff\theta\).
We also observe that the differential of the lifted mapping \((x,y,z,\theta) \mapsto ([x + \alpha\theta, y + \beta\theta, z], \theta)\) sends the global frame \((\partial_x, \partial_y, \partial_z, \partial_\theta)\) of \(\R^4\) to the global frame \((\partial_{x'}, \partial_{y'}, \partial_z, \alpha\partial_{x'} + \beta\partial_{y'}+\partial_\theta)\), and from this one checks that \(\Phi^\ast R_0 = X_1\) and \(\Phi^\ast \partial_\theta = R_2\).
It follows that
\[
    \Phi_\ast R_1 = R_0 - \partial_\theta \quad \text{and} \quad \Phi_\ast R_2 = \partial_\theta,
\]
that is, the contact action on \(\T^4\) is, in a sense, a skew-product generated by the Reeb flow of \(\lambda_0\) and the suspension flow of \(\tau\).

\begin{figure}[ht]
    \centering
    \begin{tikzpicture}[
        x={(0.574cm,-0.333cm)}, y={(0.819cm,0.233cm)}, z={(0cm,0.914cm)}, scale=1.7]
        \foreach \s/\colour/\r in {180/gray/2.1, 65/bleu1/1.6, 245/bleu1/1.6, 0/gray/2.1} {
            \filldraw[\colour, fill opacity=0.15, line join=round] (0.26, 0.31, -1.05)
                -- ({\r*cos(\s)+0.26}, {\r*sin(\s)+0.31}, -1.05) -- ({\r*cos(\s)-0.26}, {\r*sin(\s)-0.31}, 1.05)
                -- (-0.26, -0.31, 1.05) -- cycle;
            \draw[\colour, thin] (0, 0, 0) -- ({cos(\s)}, {sin(\s)}, 0);
        }
        \draw[gray, thin, dashed] plot[domain=0:360, samples=90, variable=\t] ({cos(\t)}, {sin(\t)}, 0);
        \draw[darkred, thick] (0.347, 0.413, -1.4) -- (-0.347, -0.413, 1.4) node[above] {\(\R v\)};
        \draw[-{Stealth[length=2mm]}, thick] (0, 0, 0) -- (1, 0, 0) node[below=1pt, font=\small] {\((1, 0, 0)\)};
        \draw[-{Stealth[length=2mm]}, thick, bleu1] (0, 0, 0) -- ({cos(65)}, {sin(65)}, 0) node[right] {\(X_1\)};
        \draw[-{Stealth[length=1.6mm]}] plot[domain=3:61, samples=30, variable=\t] ({0.5*cos(\t)}, {0.5*sin(\t)}, 0);
        \node[font=\footnotesize] at ({0.81*cos(33)}, {0.81*sin(33)}, 0) {\(2\pi z_0\)};
        \node[black!60, right] at (2.36, 0.31, -0.97) {\(P_0\)};
        \node[bleu1, right] at ({1.6*cos(65)-0.26}, {1.6*sin(65)-0.31}, 0.95) {\(P_{z_0}\)};
    \end{tikzpicture}
    \caption{The planes \(P_{z_0}\), spanned by \(X_1\) and \(v = (-\alpha, -\beta, 1)\), turn around the line \(\R v\) as \(z_0\) varies. No plane spanned by vectors in \(\Z^3\) contains \(v\).}
    \label{fig:planes}
\end{figure}
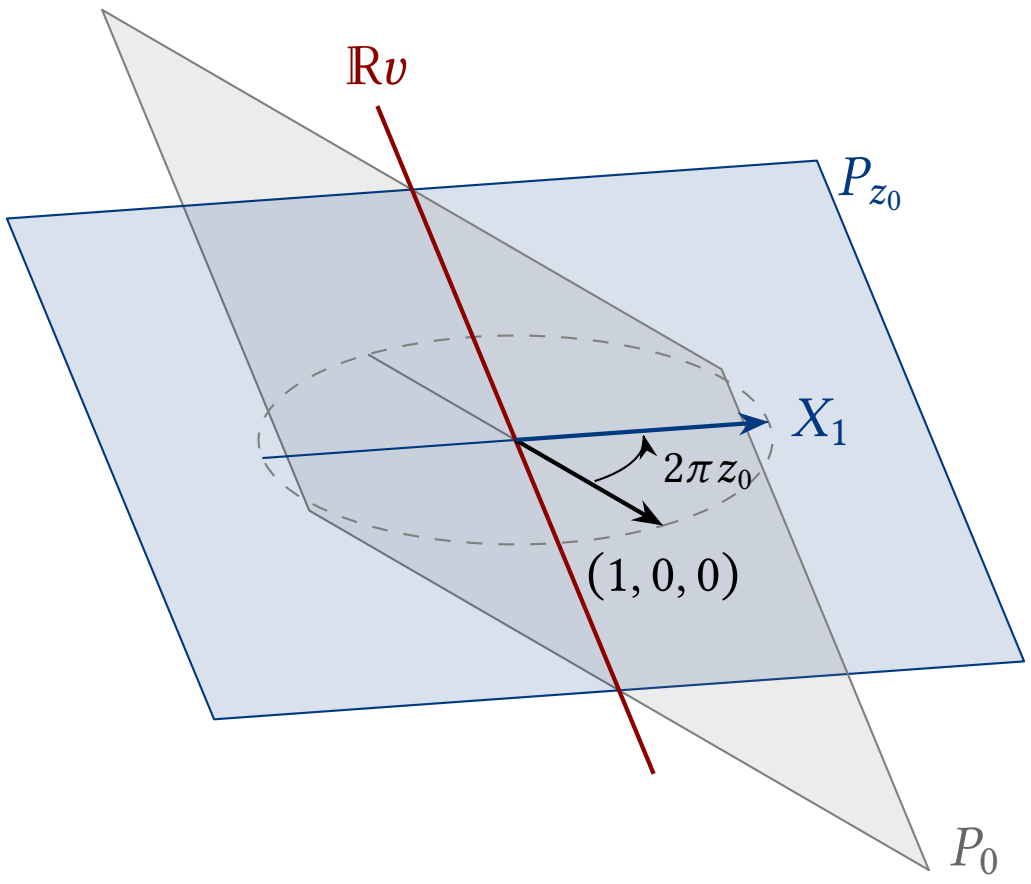

Let us now describe the contact action \(F \colon \R^2 \to \Diff(\T^4)\) and its orbit foliation \(\cF\) in more detail.
For a point \(z_0 \in \T^1\), let us consider the \(3\)-torus \(\T^3_{z_0} \coloneqq \Set{z = z_0} \subset \T^4\) with coordinates \((x, y, \theta)\).
For an element \(t = (t_1, t_2) \in \R^2\), the vector field \(X \coloneqq t_1 R_1 + t_2 R_2 = (t_1 C - (t_2 - t_1) \alpha)\partial_x + (t_1 S - (t_2 - t_1) \beta)\partial_y + (t_2 - t_1)\partial_\theta\) has no component in the \(z\)-direction, while its coefficients depend only on \(z\).
This means that each such field is tangent to \(\T^3_{z_0}\) and constant on this torus.
The time-one map of \(X\) is thus a translation on \(\T^3_{z_0}\).
Moreover, since \([R_1, R_2] = 0\), the time-one map of \(X\) is simply \(\exp(t_1R_1) \circ \exp(t_2R_2) = F^t\).
In particular, each \(\T^3_{z_0}\) is an invariant torus, and the restriction of \(F\) to such a torus acts by translations \(p \mapsto p + w_{z_0}(t)\), where
\[
    w_{z_0}(t) \coloneqq \bigl(t_1\cos(2\pi z_0), t_1\sin(2\pi z_0), 0\bigr) + (t_2 - t_1)(-\alpha, -\beta, 1) \in \R^3.
\]
In other words, the leaves of \(\cF\) in \(\T^3_{z_0}\) are the projections of the translates of the plane \(P_{z_0} \coloneqq w_{z_0}(\R^2) \subset \R^3\), and each of these planes contains the vector \((-\alpha, -\beta, 1)\) (see \Cref{fig:planes}).

Summing up, we obtain the following.

\begin{lem}\label{lem:action_description}
    For \(t = (t_1, t_2) \in \R^2\), the contact action is given by
    \[
        F^t(x, y, z, \theta) = \bigl(x + t_1 \cos(2\pi z) - (t_2-t_1) \alpha,\ y + t_1 \sin(2\pi z) - (t_2-t_1) \beta,\ z,\ \theta + (t_2 - t_1)\bigr).
    \]
\end{lem}

When we differentiate the map \(F^t\), the partial derivatives in \((x,y,\theta)\) give the identity, so that \(\diff F^t(\partial_x) = \partial_x\), \(\diff F^t(\partial_y) = \partial_y\) and \(\diff F^t(\partial_\theta) = \partial_\theta\).
In \(z\), we have \(\diff F^t(\partial_z) = \partial_z + 2\pi t_1(-S\partial_x + C\partial_y) = \partial_z + 2\pi t_1 X_2\).
Thus, with respect to the frame \((\partial_z, X_2)\), the restriction of \(\diff F^t\) to \(\xi\) is represented by the unipotent matrix
\[
    \begin{pmatrix}
        1 & 0 \\
        2\pi t_1 & 1
    \end{pmatrix}.
\]
In particular, we see that the contact action is neither transversely hyperbolic nor isometric.
Indeed, for any Riemannian metric \(g\), we have that \(\norm{\diff F^{se_1}\partial_z}_g\) goes to infinity as \(s \to \infty\), while \(\norm{\partial_z}_g\) remains uniformly bounded on \(\T^4\), so the action can not be norm-preserving on \(\xi\).
Similarly, suppose, by contradiction, that \(F\) has an Anosov element \(t = (t_1, t_2) \in \R^2\).
Then we have a splitting \(T\T^4 = E^s \oplus \cR \oplus E^u\) on which \(F^t\) acts normally hyperbolically and symplectically, with hyperbolicity constants \(K\) and \(c\).
The invariant distributions \(E^s\) and \(E^u\) are Lagrangian and must have the same rank, namely \(1\).
Let \(\pr_\xi \colon T\T^4 \to \xi\) be the projection along \(\cR\), which commutes with \(\diff F^t\) because \(F\) preserves both \(\xi\) and \(\cR\).
Let \(\norm{\cdot}\) be a norm on \(\xi\) for which \(\Set{X_2, \partial_z}\) is an orthonormal frame.
By compactness, this norm is quasi-isometric to the restriction of \(\norm{\cdot}_g\) to \(\xi\), so there is \(A \geq 1\) with \(A^{-1}\norm{\cdot} \leq \norm{\cdot}_g \leq A\norm{\cdot}\) on \(\xi\), and there is \(B > 0\) with \(\norm{\pr_\xi w}_g \leq B\norm{w}_g\) for every \(w \in T\T^4\).
Let \(v\) be a non-zero element of the stable bundle \(E^s\), so that \(\pr_\xi v \neq 0\).
Then, for every \(k \geq 0\),
\[
    \frac{\norm{\pr_\xi v}}{1 + 2\pi k\abs{t_1}} \leq \norm{\diff F^{kt}(\pr_\xi v)} = \norm{\pr_\xi (\diff F^{kt}v)} \leq AB\norm{\diff F^{kt}v}_g \leq ABK e^{-ck}\norm{v}_g,
\]
a contradiction, as the left-hand side decays polynomially with \(k\).

\begin{thm}\label{thm:no_closed_leaf}
    \(\cF\) has no compact leaf.
\end{thm}

\begin{proof}
    By \Cref{lem:action_description}, every leaf of \(\cF\) is contained in an invariant torus \(\T^3_{z_0}\).
    Moreover, every such leaf must be dense inside it, due to our choice of \(\alpha\) and \(\beta\).
    Indeed, the leaf \(\cF(x)\) contains the orbit of \(x\) under the flow of the Reeb field \(R_2\), which is just the linear translation flow by \(v = (-\alpha, -\beta, 1)\).
    For \(v \in \R^n\), the Kronecker criterion states that every orbit of the linear flow \(p \mapsto p + tv\) is dense in \(\T^n = \R^n/\Z^n\) if and only if \(\inner{v}{k} \neq 0\) for every \(k \in \Z^n \setminus \Set{0}\) (cf.\ \cite[Proposition~1.5.1]{katok_introduction_1995}).
    Since we chose the set \(\Set{1, \alpha, \beta}\) to be linearly independent over \(\Q\), we get \(0 \neq k_3 - k_1\alpha - k_2\beta\) for every non-zero \((k_1, k_2, k_3) \in \Z^3\), and thus \(\cF(x)\) is dense in \(\T^3_{z_0}\).

    Suppose, by contradiction, that \(L\) is a compact leaf of \(\cF\).
    Since it is dense, we must have \(L = \T^3_{z_0}\).
    On the other hand, \(L\) is the image of a smooth mapping \(t \mapsto x + w_{z_0}(t)\) from \(\R^2\) to \(\T^3_{z_0}\), and it must therefore have zero measure by Sard's Theorem, a contradiction.
\end{proof}

So the contact foliation \(\cF\) does not satisfy the SGWC.
To see that \(\cF\) satisfies the weak version, we need to take a closer look at its isotropy subgroups.
To that end, consider the subgroup \(\Lambda \coloneqq \Set{(m + \alpha k, n + \beta k) \given m, n, k \in \Z} \subset \R^2\) and let \(Z\) be the set of points \(z_0\) for which the line spanned by \((\cos(2\pi z_0), \sin(2\pi z_0))\) contains a non-zero point of \(\Lambda\), i.e.
\[
    Z \coloneqq \Set{z_0 \in \T^1 \given \R(\cos(2\pi z_0), \sin(2\pi z_0)) \cap \Lambda \neq \Set{0}}.
\]
We have the following.

\begin{thm}\label{thm:isotropy}
    Given \(p \in \T^3_{z_0}\), its isotropy subgroup is
    \[
        \Gamma_p = \Gamma_{z_0} = \Set{(r, r+m) \given r \in \R,\ m \in \Z \text{ and } r(\cos(2\pi z_0), \sin(2\pi z_0)) - m(\alpha, \beta) \in \Z^2}.
    \]
    More specifically, if \(z_0 \in Z\), then \(\Gamma_{z_0} \approx \Z\) and the leaves of \(\cF\) in \(\T^3_{z_0}\) are cylinders \(\T^1 \times \R\).
    If, on the other hand, \(z_0 \notin Z\), then \(\Gamma_{z_0} = 0\) and \(\T^3_{z_0}\) is foliated by planes.
    The set \(Z\) is countable, contains \(0\) and is dense in \(\T^1\), so that, in particular, \(\cF\) has infinitely many cylindrical leaves.
\end{thm}

\begin{proof}
    Write \(u_{z_0} = (\cos(2\pi z_0), \sin(2\pi z_0))\).
    From \Cref{lem:action_description}, we see that \(F^t(p) = p\) if and only if \(w_{z_0}(t) = (t_1u_{z_0}, 0) + (t_2-t_1)(-\alpha, -\beta, 1) \in \Z^3\).
    Note that this condition does not depend on the point \(p\) and, moreover, that it implies \(t_2-t_1 = m \in \Z\).
    Thus, the \((x,y)\)-component of \(w_{z_0}(t)\) is \(t_1u_{z_0} - m(\alpha, \beta)\), and writing \(t_1 = r\) gives the desired description
    \[
        \Gamma_{z_0} = \Set{(r, r+m) \given r \in \R,\ m \in \Z,\ r(\cos(2\pi z_0), \sin(2\pi z_0)) - m(\alpha, \beta) \in \Z^2}.
    \]
    Remark that this group has rank at most \(1\), as \(\cF\) has no compact leaves.

    If \((r, r+m) \in \Gamma_{z_0}\) is non-zero, then \(r \neq 0\) as well, otherwise we would have \((\alpha m, \beta m) \in \Z^2\) with \(m \neq 0\), which can never happen, as \(\alpha, \beta \in \R\setminus\Q\).
    Thus, there is some \(k \in \Z^2\) satisfying a relation
    \[
        0 \neq ru_{z_0} = m(\alpha, \beta) + k \in \R u_{z_0}\cap \Lambda,
    \]
    and so \(z_0 \in Z\).
    Conversely, if a non-zero point \(m(\alpha, \beta) + k \in \R u_{z_0}\cap \Lambda\) is equal to \(ru_{z_0}\) for some non-zero \(r\), then \(0 \neq (r, r+m) \in \Gamma_{z_0}\).
    We conclude that \(\Gamma_{z_0} = \Set{0}\) if and only if \(z_0 \notin Z\), and consequently \(\cF(p) \approx \R^2/\Gamma_p\) is a plane if and only if \(z_0 \notin Z\), as we wished.

    Finally, we see that a non-zero \(\ell \in \Lambda\) lies in the line \(\R u_{z_0}\) for exactly the two values of \(z_0\) for which \(u_{z_0} = \pm \ell/\abs{\ell}\).
    Since \(\Lambda = \Z^2 + \Z(\alpha, \beta)\) is countable, so is \(Z\).
    Moreover, since \(\Z^2 \subset \Lambda\) and the directions corresponding to non-zero points of \(\Z^2\) are dense in the circle, \(Z\) is also dense, which concludes.
\end{proof}

\begin{rmk}\label{rmk:reeb_orbits}
    The Reeb fields themselves need not have periodic orbits either.
    For instance, if \((\alpha, \beta) = (\sqrt{2}, \sqrt{3})\), neither \(R_1\) nor \(R_2\) has closed orbits.
    The orbits of \(R_2\) are dense in the tori \(\T^3_{z_0}\), as seen in the proof of \Cref{thm:no_closed_leaf}, so none of them is closed.
    In the coordinates \((x,y,\theta)\) of \(\T^3_{z_0}\), \(R_1\) is the constant field \(v = (\cos(2\pi z_0) + \alpha, \sin(2\pi z_0) + \beta, -1)\), so it has closed orbits if and only if \(sv \in \Z^3\) for some \(s > 0\).
    The \(\theta\)-component forces \(s \in \Z\), and then \(\cos(2\pi z_0) + \alpha\) and \(\sin(2\pi z_0) + \beta\) are rational.
    So a closed orbit of \(R_1\) gives \(r, s' \in \Q\) with \(\cos(2\pi z_0) = r - \sqrt{2}\) and \(\sin(2\pi z_0) = s' - \sqrt{3}\), and then
    \[
        1 = (r - \sqrt{2})^2 + (s' - \sqrt{3})^2 = r^2 + s'^2 + 5 - 2r\sqrt{2} - 2s'\sqrt{3},
    \]
    that is, \(r^2 + s'^2 + 4 = 2r\sqrt{2} + 2s'\sqrt{3}\).
    Since \(1, \sqrt{2}, \sqrt{3}\) are linearly independent over \(\Q\), this forces \(r = s' = 0\) and \(4 = 0\), a contradiction.
\end{rmk}

We can consider, for general \((\alpha, \beta) \in \R^2\), the pair \(\vec{\lambda}^{(\alpha, \beta)} \coloneqq (\lambda^{(\alpha, \beta)}_1, \lambda^{(\alpha, \beta)}_2)\) defined as in \eqref{eq:definition_counterexample}.
These still define a uniform \(2\)-contact structure on \(\T^4\) with contact distribution \(\xi = \Span\Set{\partial_z, X_2}\), as none of our computations prior to \Cref{thm:no_closed_leaf} uses the linear independence of \(\Set{1, \alpha, \beta}\).
Then we get the following.

\begin{thm}\label{thm:family_characterisation}
    The contact foliation of \(\vec{\lambda}^{(\alpha, \beta)}\) has a compact leaf if and only if the set \(\Set{1, \alpha, \beta}\) is linearly dependent over \(\Q\).
\end{thm}

\begin{proof}
    The structure is the suspension of \(\tau^{(\alpha, \beta)}(x,y,z) = (x+\alpha, y+\beta, z)\) on \((\T^3,\lambda_0)\), with \(\lambda_0 = \cos(2\pi z) \diff x + \sin(2\pi z) \diff y\).
    The closed Reeb orbits of \(\lambda_0\) are the lines of direction \(k\) in the tori \(\Set{z = z_0}\) with \((\cos(2\pi z_0), \sin(2\pi z_0))\) a positive multiple of a primitive \(k \in \Z^2\).
    By \Cref{lem:action_description}, the description of \(\Gamma_{z_0}\) in \Cref{thm:isotropy} holds for every \((\alpha, \beta) \in \R^2\), and the leaves in \(\T^3_{z_0}\) are compact if and only if \(\Gamma_{z_0}\) has rank \(2\).
    The homomorphism \(\Gamma_{z_0} \to \Z\), \((r, r+m) \mapsto m\), has kernel \(\Set{(r, r) \given r(\cos(2\pi z_0), \sin(2\pi z_0)) \in \Z^2}\), of rank \(1\) if the Reeb orbits of \(\lambda_0\) in \(\Set{z = z_0}\) are closed and trivial otherwise.
    So \(\Gamma_{z_0}\) has rank \(2\) if and only if these orbits are closed, say of direction \(k\), and the homomorphism is non-zero, that is, \(m(\alpha, \beta) \in \R k + \Z^2\) for some \(m \geq 1\).
    Hence a compact leaf exists if and only if, for some primitive \(k \in \Z^2\) and some \(m \geq 1\), \(m(\alpha, \beta) \in \R k + \Z^2\).

    The functional \(\ell(v) \coloneqq k_2v_1 - k_1v_2\) has kernel \(\R k\) and maps \(\Z^2\) onto \(\Z\), because \(k\) is primitive, so \(m(\alpha, \beta) \in \R k + \Z^2\) if and only if \(m(\alpha k_2 - \beta k_1) \in \Z\).
    Therefore a compact leaf exists if and only if \(\alpha k_2 - \beta k_1 \in \Q\) for some \(k \in \Z^2 \setminus \Set{0}\).
    If \(\alpha k_2 - \beta k_1 = r \in \Q\), this is a non-trivial rational relation.

    Conversely, a relation \(l\alpha + m\beta + n = 0\) with \(l, m, n \in \Z\) not all zero has \((l, m) \neq 0\), and \(k \coloneqq (-m, l)/\gcd(l, m)\) gives \(\alpha k_2 - \beta k_1 = -n/\gcd(l, m) \in \Q\), which concludes.
\end{proof}

Thus, we have a smooth family \((\alpha, \beta) \mapsto \vec{\lambda}^{(\alpha, \beta)}\) of uniform \(2\)-contact structures on \(\T^4\), with the same contact distribution, which satisfy the SGWC exactly when \(1, \alpha, \beta\) are linearly dependent over \(\Q\).
In particular, the SGWC fails for every \((\alpha, \beta)\) outside a countable union of lines in \(\R^2\).

\section{Higher dimensions}
    \label{sec:higher.dimensions}
    The contact foliation of \Cref{sec:counterexample} is linear on the tori \(\T^3_{z_0}\), which are the orbits of a free action of \(\T^3\) on \(\T^4\) preserving \(\lambda_1\) and \(\lambda_2\).
In this section we construct \(q\)-contact structures with the same property in higher dimensions, first on products of tori and spheres and then on principal torus bundles.
Every \(q\)-contact structure on a closed manifold that is invariant under a locally free torus action satisfies the WGWC \cite[Theorem~3.2]{finamore_contact_2023}, so we focus on the SGWC.

\subsection{Products of tori and spheres}

Let \(n \geq 1\) and \(q \geq 2\), and fix vectors \(a_1, \ldots, a_{q-1} \in \R^{n+1}\), with coordinates \(a_s = (a_{s,1}, \ldots, a_{s,n+1})\).
On the closed manifold \(\T^{n+q} \times S^n\) we use the coordinates \((x, \theta) = (x_1, \ldots, x_{n+1}, \theta_1, \ldots, \theta_{q-1})\) of \(\T^{n+q} = \R^{n+q}/\Z^{n+q}\) and the position vector \(u = (u_1, \ldots, u_{n+1})\) of the unit sphere \(S^n \subset \R^{n+1}\).
Consider the closed \(1\)-forms
\[
    \mu_j \coloneqq \diff x_j + \sum_{s=1}^{q-1} a_{s,j} \diff\theta_s, \quad j = 1, \ldots, n+1,
\]
and define
\begin{equation}\label{eq:definition_products}
    \lambda_1 \coloneqq \sum_{j=1}^{n+1} u_j \mu_j \quad \text{and} \quad \lambda_{1+s} \coloneqq \lambda_1 + \diff\theta_s, \quad s = 1, \ldots, q-1.
\end{equation}
For \(n = 1\), \(q = 2\), \(a_1 = (\alpha, \beta)\) and \(u = (\cos(2\pi z), \sin(2\pi z))\), these are the forms in \eqref{eq:definition_counterexample}.

\begin{prp}\label{prp:products_structure}
    The forms in \eqref{eq:definition_products} define a uniform \(q\)-contact structure on \(\T^{n+q} \times S^n\), whose contact action is given by
    \[
        F^t(x, \theta, u) = \Bigl(x + t_1 u - \sum_{s=1}^{q-1} (t_{1+s} - t_1) a_s,\ \theta + (t_2 - t_1, \ldots, t_q - t_1),\ u\Bigr).
    \]
\end{prp}

\begin{proof}
    Write a tangent vector at \((x, \theta, u)\) as \(V = (X, Y, v)\), with \(X \in \R^{n+1}\), \(Y \in \R^{q-1}\) and \(v \in T_uS^n = u^\perp\), and let \(\mu(V) = X + \sum_s Y_s a_s \in \R^{n+1}\) be the vector with coordinates \(\mu_j(V)\).
    The forms \(\mu_j\) and \(\diff\theta_s\) are closed, so \(\diff\lambda_1 = \cdots = \diff\lambda_q = \sum_j \diff u_j \wedge \mu_j\), that is,
    \[
        \diff\lambda_i(V, V') = \inner{v}{\mu(V')} - \inner{v'}{\mu(V)}.
    \]
    If \(V\) belongs to the kernel of this \(2\)-form, then taking \(V' = (X', 0, 0)\) we get \(\inner{v}{X'} = 0\) for every \(X' \in \R^{n+1}\), so that \(v = 0\), and then \(\mu(V)\) is orthogonal to \(u^\perp\).
    Hence
    \[
        \ker \diff\lambda_i = \Set[\Big]{(X, Y, 0) \given X + \sum_s Y_s a_s \in \R u},
    \]
    a bundle of rank \(q\).
    On the other hand, \(\xi = \ker\lambda_1 \cap \bigcap_s \ker\diff\theta_s = \Set{(X, 0, v) \given X \in u^\perp}\) has rank \(2n\), and \(\diff\lambda_i(V, V') = \inner{v}{X'} - \inner{v'}{X}\) for \(V, V' \in \xi\), which is the canonical symplectic form on \(u^\perp \oplus u^\perp\).
    Therefore \(\xi\) is complementary to \(\cR = \ker \diff\lambda_i\), and \(\vec{\lambda}\) is a uniform \(q\)-contact structure.

    Its Reeb fields are
    \[
        R_{1+s} = \partial_{\theta_s} - \sum_j a_{s,j}\partial_{x_j} \quad \text{and} \quad R_1 = \sum_j u_j\partial_{x_j} - \sum_s R_{1+s}.
    \]
    Indeed, \(\mu(R_{1+s}) = 0\) and \(\mu(R_1) = u\), so these fields are tangent to \(\cR\), and the relations \(\lambda_i(R_j) = \delta_{ij}\) follow from \eqref{eq:definition_products}.
    For \(t \in \R^q\), the field
    \[
        \sum_i t_iR_i = t_1 \sum_j u_j\partial_{x_j} + \sum_s (t_{1+s} - t_1) R_{1+s}
    \]
    is tangent to each torus \(\T^{n+q} \times \Set{u}\) and constant on it, so its time-one map is the translation in the statement.
\end{proof}

We say that a leaf \emph{lies over} \(u \in S^n\) if it is contained in the torus \(\T^{n+q} \times \Set{u}\).
The following generalises \Cref{thm:family_characterisation}.
\begin{thm}\label{thm:products}
    Let \(\cF\) be the contact foliation of the \(q\)-contact structure defined on \(\T^{n+q} \times S^n\) by \eqref{eq:definition_products}.
    \begin{enumerate}
        \item\label{itm:products-weak} If \(u \in S^n\) is a multiple of a vector in \(\Z^{n+1}\), then the leaves over \(u\) are not planes.
        In particular, \(\cF\) satisfies the WGWC.
        \item\label{itm:products-compact} \(\cF\) has a compact leaf if and only if there is a non-zero \(\kappa \in \Z^{n+1}\) such that \(a_1, \ldots, a_{q-1} \in \R\kappa + \Q^{n+1}\).
        \item\label{itm:products-independent} If \(\Set1 \cup \Set{a_{s,j}}_{s,j}\) is linearly independent over \(\Q\), then \(\cF\) has no compact leaf.
        In this case the set of all \(u \in S^n\) over which the leaves are not planes is countable and dense.
    \end{enumerate}
\end{thm}

\begin{proof}
    By \Cref{prp:products_structure}, \(F^t\) fixes a point over \(u\) if and only if the numbers \(m_s \coloneqq t_{1+s} - t_1\) are integers and \(t_1u - \sum_s m_sa_s \in \Z^{n+1}\).
    Thus the isotropy subgroup of every point over \(u\) is
    \[
        \Gamma_u = \Set[\Big]{(r, r + m_1, \ldots, r + m_{q-1}) \given r \in \R,\ m \in \Z^{q-1} \text{ and } ru - \sum_s m_sa_s \in \Z^{n+1}}.
    \]
    Let \(\rho \colon \Gamma_u \to \Z^{q-1}\) be the homomorphism \((r, r + m_1, \ldots, r + m_{q-1}) \mapsto m\).
    Its kernel is \(\Set{(r, \ldots, r) \given ru \in \Z^{n+1}}\), which has rank \(1\) if \(u\) is a multiple of a vector in \(\Z^{n+1}\) and is trivial otherwise.
    This proves \ref{itm:products-weak}.

    A leaf over \(u\) is compact if and only if \(\Gamma_u\) has rank \(q\), that is, if and only if \(\ker\rho\) has rank \(1\) and \(\rho(\Gamma_u)\) has rank \(q-1\).
    The first condition means that \(\R u = \R\kappa\) for some non-zero \(\kappa \in \Z^{n+1}\).
    The second one means that there is an integer \(N \geq 1\) such that \(\rho(\Gamma_u)\) contains \(N\Z^{q-1}\), that is, such that \(Na_s \in \R u + \Z^{n+1}\) for every \(s\).
    Such an \(N\) exists if and only if \(a_s \in \R u + \Q^{n+1}\) for every \(s\), and \ref{itm:products-compact} follows.

    Suppose now that \(1\) and the numbers \(a_{s,j}\) are linearly independent over \(\Q\).
    If \(u\) is not a multiple of a vector in \(\Z^{n+1}\), then \(\rho\) is injective and \(\Gamma_u\) has rank at most \(q-1\).
    Otherwise, \(\R u = \R\kappa\) for some non-zero \(\kappa \in \Z^{n+1}\) and, since \(n+1 \geq 2\), there is a non-zero \(\kappa' \in \Z^{n+1}\) with \(\inner{\kappa'}{\kappa} = 0\).
    For any element of \(\Gamma_u\), the product of the integer vector \(ru - \sum_s m_sa_s\) with \(\kappa'\) gives
    \[
        \sum_{s,j} m_s\kappa'_j a_{s,j} \in \Z,
    \]
    so that \(m_s\kappa'_j = 0\) for all \(s\) and \(j\), and therefore \(m = 0\).
    Hence \(\Gamma_u = \ker\rho \approx \Z\), and the leaves over \(u\) are cylinders \(\T^1 \times \R^{q-1}\).
    As \(q \geq 2\), in both cases the leaves over \(u\) are not compact.

    Finally, let \((r, r + m_1, \ldots, r + m_{q-1})\) be a non-zero element of some \(\Gamma_u\).
    Then \(r \neq 0\), otherwise we would have \(m \neq 0\) and \(\sum_s m_sa_s \in \Z^{n+1}\), against the linear independence.
    So \(ru\) is a non-zero element of the group \(\Lambda \coloneqq \Z^{n+1} + \Z a_1 + \cdots + \Z a_{q-1}\), and \(u = \pm w/\abs{w}\) for \(w = ru\).
    Since \(\Lambda\) is countable, so is the set of points \(u\) over which the leaves are not planes.
    By \ref{itm:products-weak}, it contains the directions of all non-zero vectors in \(\Z^{n+1}\), which are dense in \(S^n\).
\end{proof}

\begin{cor}\label{cor:all_dimensions}
    For every \(n \geq 1\) and \(q \geq 2\) there is a closed uniform \(q\)-contact manifold of dimension \(2n+q\) which satisfies the WGWC and does not satisfy the SGWC.
\end{cor}

When \(n \geq 2\), the linear dependence over \(\Q\) of \(1\) and the numbers \(a_{s,j}\) does not imply the existence of a compact leaf.
Take, for instance, \(n = q = 2\) and \(a_1 = (\sqrt{2}, \sqrt{3}, 0)\).
If \(a_1 = r\kappa + c\) with \(\kappa \in \Z^3\) and \(c \in \Q^3\), then \(r\) is irrational and \(r\kappa_3 = -c_3\), so \(\kappa_3 = 0\), and \(\kappa_2\sqrt{2} - \kappa_1\sqrt{3} \in \Q\) gives \(\kappa_1 = \kappa_2 = 0\).

\begin{rmk}\label{rmk:products_geometry}
    The form \(\lambda_0 \coloneqq \sum_j u_j\diff x_j\) on \(\T^{n+1} \times S^n\) is the canonical contact form of the unit cotangent bundle of the flat torus \(\T^{n+1}\), and its Reeb flow \((x, u) \mapsto (x + tu, u)\) is the geodesic flow (cf.\ \cite[Section~2.2]{hutchings_taubess_2009}).
    The translations \(\tau_s(x, u) = (x + a_s, u)\) are commuting strict contactomorphisms of \(\lambda_0\).
    As in \Cref{sec:counterexample}, the map \((x, \theta, u) \mapsto ([x + \sum_s \theta_sa_s], u, \theta)\) identifies \(\T^{n+q} \times S^n\) with the quotient of \((\T^{n+1} \times S^n) \times \R^{q-1}\) by the action of \(\Z^{q-1}\) generated by the maps \((p, \theta) \mapsto (\tau_s(p), \theta + e_s)\), and \(\lambda_1\) with the form induced by \(\lambda_0\).
    Moreover, \(\diff F^t(X, 0, v) = (X + t_1v, 0, v)\) for \((X, 0, v) \in \xi\), so the contact action is again parabolic.
\end{rmk}

\subsection{Principal torus bundles}

Let \(B\) be a closed connected manifold of dimension \(n \geq 1\), let \(q \geq 1\) and put \(m \coloneqq n+q\).
Let \(\pi \colon M \to B\) be a principal bundle with group \(\T^m = \R^m/\Z^m\), endowed with a connection form \(\Theta \in \Omega^1(M; \R^m)\).
We denote by \(X^\#\) the fundamental field of \(X \in \R^m\), so that \(\Theta(X^\#) = X\).

\begin{dfn}\label{dfn:torus-fibred}
    Let \(f_1, \ldots, f_q \colon B \to (\R^m)^\ast\) be smooth maps such that, for every \(b \in B\),
    \begin{enumerate}
        \item\label{itm:common-image} the differentials \(\diff f_1(b), \ldots, \diff f_q(b)\) are injective and have the same image, denoted by \(A_b \subset (\R^m)^\ast\);
        \item\label{itm:basis} \((\R^m)^\ast = A_b \oplus \Span\Set{f_1(b), \ldots, f_q(b)}\).
    \end{enumerate}
    Consider the \(1\)-forms on \(M\) given by \(\lambda_i(V) \coloneqq f_i(\pi(p))(\Theta(V))\), for \(V \in T_pM\).
    We say that the collection \(\vec{\lambda} = (\lambda_1, \ldots, \lambda_q)\) is \emph{torus-fibred} over \(B\).
\end{dfn}

Thus, the maps \(f_i\) are immersions with the same tangent image $A_b$ at each $b$, and their values \(f_1(b), \ldots, f_q(b)\) span a complement of $A_b$.
We denote by \(\Pi_b \coloneqq \Ann(A_b) \subset \R^m\) the \(q\)-plane on which all the functionals in \(A_b\) vanish.
The restriction map \((\R^m)^\ast \to \Pi_b^\ast\) is onto and has kernel \(A_b\), so by \ref{itm:basis} the restrictions of \(f_1(b), \ldots, f_q(b)\) to \(\Pi_b\) form a basis of \(\Pi_b^\ast\).

\begin{prp}\label{prp:torus-fibred}
    Every torus-fibred collection \(\vec{\lambda}\) is a \(q\)-contact structure on \(M\).
    Its contact action is given by
    \[
        F^t(p) = p \cdot \exp\bigl(t_1r_1(b) + \cdots + t_qr_q(b)\bigr), \quad b = \pi(p),
    \]
    where \(\exp \colon \R^m \to \T^m\) is the projection and \(r_1(b), \ldots, r_q(b)\) is the basis of \(\Pi_b\) dual to the restrictions of \(f_1(b), \ldots, f_q(b)\).
    In particular, the leaf through \(p\) is \(p \cdot \exp(\Pi_b)\), and \(\Gamma_p \approx \Pi_b \cap \Z^m\).
\end{prp}

\begin{proof}
    Let \(p \in M\), \(b = \pi(p)\) and \(K_b \coloneqq \ker f_1(b) \cap \cdots \cap \ker f_q(b)\).
    The functionals \(f_1(b), \ldots, f_q(b)\) are linearly independent and no non-zero vector of \(\Pi_b\) is annihilated by all of them, so that \(\dim K_b = n\) and \(\R^m = \Pi_b \oplus K_b\).
    It follows that the intersection of the kernels of \(\lambda_1, \ldots, \lambda_q\) at \(p\),
    \[
        \xi_p = \Set{V \in T_pM \given \Theta(V) \in K_b},
    \]
    has dimension \(2n\) and is complementary to \(\cR_p \coloneqq \Set{X^\#(p) \given X \in \Pi_b}\).

    Let \(f_{ij}\) and \(\Theta_j\) be the components of \(f_i\) and \(\Theta\), so that \(\lambda_i = \sum_j f_{ij}\Theta_j\), where we omit the pull-backs by \(\pi\).
    Since \(\T^m\) is abelian, each \(\diff\Theta_j\) is the pull-back of a \(2\)-form on \(B\), and therefore \(\iota_{X^\#}\diff\Theta_j = 0\) for \(X \in \R^m\).
    As \(\diff f_{ij}(X^\#) = 0\) too, we get
    \begin{equation}\label{eq:torus-fibred_differential}
        \diff\lambda_i(V, X^\#) = \sum_j \diff f_{ij}(V)\Theta_j(X^\#) = \diff f_i(\pi_\ast V)(X)
    \end{equation}
    for all \(V \in T_pM\) and \(X \in \R^m\).
    If \(X \in \Pi_b\), the right-hand side vanishes by the definition of \(\Pi_b\), so \(\cR_p\) is contained in the kernel of every \(\diff\lambda_i\).

    We claim that \(\diff\lambda_i\) is non-degenerate on \(\xi_p\).
    Indeed, let \(V \in \xi_p\) be such that \(\diff\lambda_i(V, \cdot)\) vanishes on \(\xi_p\).
    By \eqref{eq:torus-fibred_differential}, the functional \(\diff f_i(\pi_\ast V) \in A_b\) vanishes on \(K_b\), and it also vanishes on \(\Pi_b\), so it is zero.
    As \(f_i\) is an immersion, \(\pi_\ast V = 0\), that is, \(V = X^\#(p)\) with \(X \in K_b\).
    Applying \eqref{eq:torus-fibred_differential} again, we have \(\diff f_i(\pi_\ast V')(X) = 0\) for every \(V' \in \xi_p\), and since \(\pi_\ast(\xi_p) = T_bB\) this gives \(X \in \Pi_b \cap K_b = 0\).
    Hence \((\xi, \diff\lambda_i)\) is a symplectic vector bundle and \(\ker\diff\lambda_i = \cR\) for every \(i\), so \(\vec{\lambda}\) is a \(q\)-contact structure.

    The fields \(R_k(p) \coloneqq r_k(b)^\#(p)\) are tangent to \(\cR\) and satisfy \(\lambda_i(R_k) = f_i(b)(r_k(b)) = \delta_{ik}\), so they are the Reeb fields.
    On the fibre over \(b\), the field \(\sum_k t_kR_k\) is the fundamental field of the fixed vector \(\sum_k t_kr_k(b)\), which gives the formula for \(F^t\).
    Finally, \(\T^m\) acts freely on \(M\), so \(F^t(p) = p\) if and only if \(\sum_k t_kr_k(b) \in \Z^m\), which concludes.
\end{proof}

The structures defined by \eqref{eq:definition_products} are torus-fibred over \(S^n\).
On the trivial bundle with connection form \(\Theta = (\diff x, \diff\theta)\), they correspond to the maps
\[
    f_1(u) = \bigl(u, \inner{u}{a_1}, \ldots, \inner{u}{a_{q-1}}\bigr) \quad \text{and} \quad f_{1+s} = f_1 + e^\ast_{n+1+s},
\]
where \(e^\ast_1, \ldots, e^\ast_{n+q}\) is the canonical basis of \((\R^{n+q})^\ast\), and then \(\Pi_u = \Set{(X, Y) \given X + \sum_s Y_sa_s \in \R u}\).
For \(q = 1\), condition \ref{itm:basis} of \Cref{dfn:torus-fibred} says that the immersion \(f_1 \colon B \to (\R^{n+1})^\ast\) is transverse to the lines through the origin, so \(f_1/\abs{f_1}\) is a covering map from \(B\) to \(S^n\).
The structures obtained in this case are the contact toric manifolds with a free torus action, classified by Lerman \cite[Theorem~2.18]{lerman_contact_2001}.
For \(q \geq 2\) there is no such restriction: every closed connected hypersurface of \(\R^{n+1}\) is the base of a torus-fibred structure, as the proof of \Cref{prp:simply_connected} shows.

As before, the leaves \emph{over} \(b \in B\) are those contained in the fibre \(\pi^{-1}(b)\).

\begin{thm}\label{thm:torus-fibred}
    Let \(\vec{\lambda}\) be torus-fibred over \(B\), with contact foliation \(\cF\).
    For \(v \in \Z^m \setminus \Set{0}\), let \(h_v \colon B \to \R\) be the function \(h_v(b) \coloneqq f_1(b)(v)\).
    \begin{enumerate}
        \item\label{itm:fibred-weak} If \(b\) is a critical point of some \(h_v\), then the leaves over \(b\) are not planes.
        In particular, \(\cF\) satisfies the WGWC.
        \item\label{itm:fibred-compact} The leaves over \(b\) are compact if and only if \(\Pi_b\) is spanned by vectors in \(\Z^m\), that is, if and only if \(b\) is a common critical point of \(h_{v_1}, \ldots, h_{v_q}\) for some linearly independent \(v_1, \ldots, v_q \in \Z^m\).
        \item\label{itm:fibred-generic} For every \(L \in \gl(m, \R)\), the maps \(b \mapsto f_i(b) \circ L\) and the connection form \(\Theta\) also define a torus-fibred \(q\)-contact structure on \(M\).
        If \(q \geq 2\), then for all \(L\) outside a set of measure zero every leaf of the corresponding contact foliation is diffeomorphic to \(\R^q\) or \(\T^1 \times \R^{q-1}\).
        In particular, this foliation has no compact leaf.
    \end{enumerate}
\end{thm}

\begin{proof}
    Since \(\diff h_v(w) = \diff f_1(w)(v)\) for \(w \in T_bB\), the point \(b\) is critical for \(h_v\) if and only if \(v \in \Ann(A_b) = \Pi_b\).
    In this case, \(v\) is a non-zero element of \(\Pi_b \cap \Z^m \approx \Gamma_p\) for every \(p\) over \(b\), so the leaves over \(b\) are not planes.
    As \(B\) is closed, every \(h_v\) has critical points, and \ref{itm:fibred-weak} follows.
    The leaves over \(b\) are compact if and only if \(\Pi_b \cap \Z^m\) has rank \(q\), that is, if and only if \(\Pi_b\) contains \(q\) linearly independent vectors of \(\Z^m\), which proves \ref{itm:fibred-compact}.

    Fix $L \in \gl(m, \R)$. Since $L$ is invertible, the maps $b \mapsto f_i(b) \circ L$ still satisfy the conditions of \Cref{dfn:torus-fibred}. Their associated $q$-planes are $L^{-1}\Pi_b$.
    Suppose that \(q \geq 2\), and let us say that a subspace of \(\R^m\) is rational if it is spanned by vectors in \(\Z^m\).
    If a leaf of the new contact foliation over \(b\) is not diffeomorphic to \(\R^q\) or \(\T^1 \times \R^{q-1}\), then \(L^{-1}\Pi_b \cap \Z^m\) has rank at least \(2\) by \Cref{prp:torus-fibred}.
    In this case, \(L^{-1}\Pi_b\) contains a rational \(2\)-plane \(P\), so that \(LP\) belongs to
    \[
        G \coloneqq \Set{W \in \operatorname{Gr}_2(\R^m) \given W \subset \Pi_b \text{ for some } b \in B}.
    \]
    The pairs \((b, W)\) with \(b \in B\) and \(W \in \operatorname{Gr}_2(\Pi_b)\) form a closed manifold of dimension \(n + 2(q-2)\), and \(G\) is its image under the smooth map \((b, W) \mapsto W\).
    The Grassmannian \(\operatorname{Gr}_2(\R^m)\) has larger dimension, namely \(2(m-2) = 2n + 2(q-2)\), so \(G\) has measure zero by Sard's Theorem.
    For each \(P\), the map \(\gl(m, \R) \to \operatorname{Gr}_2(\R^m)\) given by \(L \mapsto LP\) is a submersion, because \(\gl(m, \R)\) acts transitively on the Grassmannian, and therefore the set of all \(L\) with \(LP \in G\) has measure zero.
    As there are countably many rational \(2\)-planes, \ref{itm:fibred-generic} follows.
\end{proof}

\begin{figure}[ht]
    \centering
    \begin{tikzpicture}[
        scale=2,
        declare function={
            s(\z) = -0.48*cos(2*\z + 40); 
            px(\z) = (0.469*sin(\z) + 0.883*cos(\z))/sqrt(1 + s(\z)^2);
            py(\z) = (0.359*sin(\z) - 0.191*cos(\z) + 0.914*s(\z))/sqrt(1 + s(\z)^2);
        }]
        \draw[gray!70, fill=gray!6] (0, 0) circle (1);
        \foreach \a/\b/\c/\d in {-0.608/0.641/0.794/0.490, -0.211/-0.419/-0.977/0.091, 1/0/0/-0.407, -0.799/-0.525/-0.601/0.698, -0.123/0.265/0.992/0.033, 0.763/0.554/0.646/-0.655, -0.938/0.098/0.346/0.265, 0.633/-0.457/-0.774/-0.374, -0.781/-0.010/-0.624/0.012}
            \draw[gray!80] plot[domain=0:180, samples=50, variable=\t] ({\a*cos(\t)+\b*sin(\t)}, {\c*cos(\t)+\d*sin(\t)});
        \draw[bleu1, densely dashed] plot[domain=30:207, samples=80, variable=\z] ({px(\z)}, {py(\z)});
        \draw[bleu1, very thick] plot[domain=207:390, samples=100, variable=\z] ({px(\z)}, {py(\z)}) node[right] {\(\Pi_b\)};
        \foreach \p in {(0.781,0.625), (0,0.914), (0.624,-0.781), (0.883,-0.191), (0.624,0.511), (-0.956,-0.119), (-0.781,0.430), (-0.332,-0.900), (-0.469,-0.359), (-0.332,0.392), (0.239,-0.845), (0.292,-0.389), (0.239,0.210)}
            \fill \p circle (0.7pt);
    \end{tikzpicture}
    \caption{Planes of \(\R^3\), given by unit normals up to sign, for \(n = 1\) and \(q = 2\). The curve \(b \mapsto \Pi_b\) meets every great circle of planes containing a given \(v \in \Z^3\), but may avoid all rational planes (some shown as dots).}
    \label{fig:grassmannian}
\end{figure}
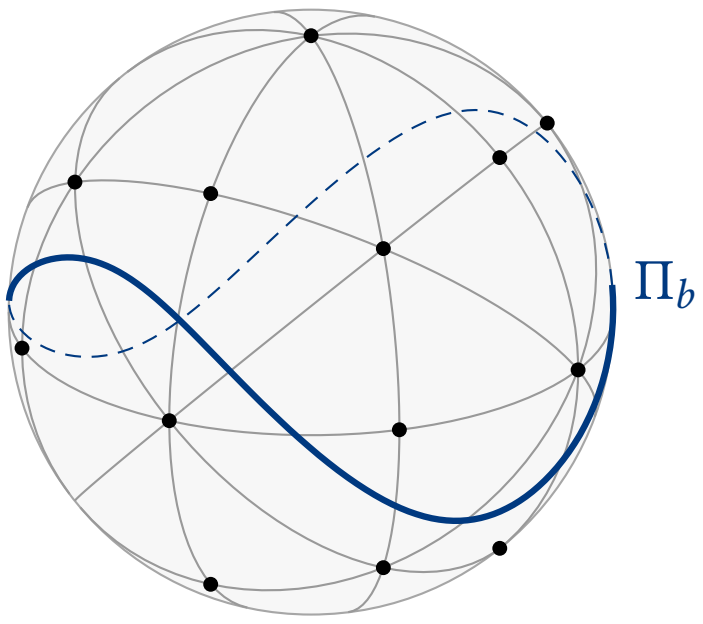

\begin{rmk}\label{rmk:dimension_count}
    Composing the maps \(f_i\) with \(L\) amounts to replacing the lattice \(\Z^m\) by \(L\Z^m\).
    For instance, the structures defined by \eqref{eq:definition_products} are obtained from the case \(a_1 = \cdots = a_{q-1} = 0\) by taking \(L(X, Y) = (X + \sum_s Y_sa_s, Y)\).

    The planes in \(\operatorname{Gr}_q(\R^m)\) containing a given \(l\)-dimensional subspace form a submanifold of codimension \(ln\).
    For \(l = 1\) this is the dimension of \(B\), and by the proof of \Cref{thm:torus-fibred}\ref{itm:fibred-weak} the map \(b \mapsto \Pi_b\) meets all of these submanifolds.
    For \(l \geq 2\) the codimension is larger than \(\dim B\), and the map generically avoids the submanifolds given by rational subspaces (those spanned by vectors in \(\Z^m\)), which are countably many (see \Cref{fig:grassmannian}).
    Thus, for $q \geq 2$, a generic torus-fibred structure may have no leaf with two independent periodic directions. In this class, the WGWC can therefore hold even when no leaf has more than one periodic direction.

    On the other hand, rational $q$-planes are dense in $\operatorname{Gr}_q(\R^m)$, so matrices $L$ for which the corresponding structure has a compact leaf are dense in $\gl(m, \R)$. Theorem~\ref{thm:torus-fibred} gives the complementary generic statement: outside a set of measure zero, there are no compact leaves.
    Hence a torus-fibred structure with \(q \geq 2\) has arbitrarily small perturbations with compact leaves and arbitrarily small perturbations without them.
\end{rmk}

In its original formulation, the Weinstein conjecture included the hypothesis \(H^1(M; \R) = 0\) \cite{weinstein_hypotheses_1979}.
This hypothesis is not satisfied by the manifolds in \Cref{cor:all_dimensions}, for a closed uniform \(q\)-contact manifold fibres over \(\T^{q-1}\) \cite[Theorem~2.2]{finamore_contact_2023}.
Using non-uniform structures and non-trivial bundles, we show that the SGWC fails for simply connected manifolds as well.

\begin{prp}\label{prp:simply_connected}
    For every \(n \geq 4\) and \(q \geq 2\) there is a closed simply connected \(q\)-contact manifold of dimension \(2n+q\) which satisfies the WGWC and does not satisfy the SGWC.
\end{prp}

\begin{proof}
    Take \(n+q\) disjoint round \(2\)-spheres in \(\R^{n+1}\).
    Each round \(S^2 \subset \R^{n+1}\) has trivial normal bundle: its normal bundle is the sum of the radial line bundle in \(\R^3\) and a trivial \((n-2)\)-plane bundle.
    Hence the boundary of a sufficiently small closed tubular neighbourhood is diffeomorphic to the unit sphere bundle \(S(\nu S^2) \cong S^2 \times S^{n-2}\).
    Connecting these boundaries by thin tubes, we obtain a closed hypersurface \(B \subset \R^{n+1}\) diffeomorphic to the connected sum of \(n+q\) copies of \(S^2 \times S^{n-2}\) (see \Cref{fig:hypersurface}).
    As \(n \geq 4\), \(B\) is simply connected and \(H^2(B; \Z)\) is free of rank at least \(n+q\).

    \begin{figure}[ht]
        \centering
        \begin{tikzpicture}[
            declare function={
                ss = 0.45; cc = 0.893; rr = 0.3; hh = 0.09; 
                del(\t) = sqrt((ss*cos(\t))^2 + sin(\t)^2);
                ox(\t) = cos(\t)*(1 + rr*ss/del(\t)); oy(\t) = sin(\t)*(ss + rr/del(\t)); 
                ix(\t) = cos(\t)*(1 - rr*ss/del(\t)); iy(\t) = sin(\t)*(ss - rr/del(\t)); 
            },
            surface/.style={draw=bleu1, thick, fill=bleu1, fill opacity=0.15, draw opacity=1, line join=round},
            every plot/.style={samples=60, variable=\t}]
            \draw[surface] (5.15, hh) -- (4.85, hh) .. controls +(-0.15, 0) and +(0.05, -0.11) .. ({3.3+ox(12)}, {oy(12)})
                -- plot[domain=12:168] ({3.3+ox(\t)}, {oy(\t)}) .. controls +(-0.05, -0.11) and +(0.12, 0) .. (1.75, hh)
                -- (1.55, hh) .. controls +(-0.12, 0) and +(0.05, -0.11) .. ({ox(12)}, {oy(12)})
                -- plot[domain=12:348, samples=120] ({ox(\t)}, {oy(\t)}) .. controls +(0.05, 0.11) and +(-0.12, 0) .. (1.55, -hh)
                -- (1.75, -hh) .. controls +(0.12, 0) and +(-0.05, 0.11) .. ({3.3+ox(192)}, {oy(192)})
                -- plot[domain=192:348] ({3.3+ox(\t)}, {oy(\t)}) .. controls +(0.05, 0.11) and +(-0.15, 0) .. (4.85, -hh) -- (5.15, -hh);
            \node at (5.45, 0) {\(\cdots\)};
            \draw[surface] (5.75, hh) -- (6.05, hh) .. controls +(0.15, 0) and +(-0.05, -0.11) .. ({7.6+ox(168)}, {oy(168)})
                -- plot[domain=168:-168, samples=120] ({7.6+ox(\t)}, {oy(\t)}) .. controls +(-0.05, 0.11) and +(0.15, 0) .. (6.05, -hh) -- (5.75, -hh);
            \foreach \x in {0, 3.3, 7.6} {
                \fill[white] plot[domain=33.4:146.6] ({\x+ix(\t)}, {iy(\t)}) -- plot[domain=213.4:326.6] ({\x+ix(\t)}, {iy(\t)}) -- cycle;
                \draw[bleu1, thick] plot[domain=33.4:146.6] ({\x+ix(\t)}, {iy(\t)});
                \draw[bleu1, thick] plot[domain=196:344] ({\x+ix(\t)}, {iy(\t)});
                \draw[black!65, dashed] (\x, 0) ellipse (1 and ss);
            }
            \draw[thin] ({cos(240)}, {ss*sin(240)}) -- (-0.68, -0.95) node[below, inner sep=2pt] {\(S^2\)};
            \draw[thick] plot[domain=-59.8:120.2] ({3.3+0.5*(1+rr*cos(\t))}, {-0.866*ss*(1+rr*cos(\t))+rr*cc*sin(\t)});
            \draw[thick, dotted] plot[domain=120.2:300.2] ({3.3+0.5*(1+rr*cos(\t))}, {-0.866*ss*(1+rr*cos(\t))+rr*cc*sin(\t)});
            \draw[thin] (3.98, -0.68) -- (4.1, -0.95) node[below, inner sep=2pt] {\(S^{n-2}\)};
        \end{tikzpicture}
        \caption{The intersection of \(B\) with a \(3\)-dimensional subspace, where \(S^2\) (dashed) and \(S^{n-2}\) appear as circles. Note that \(B\) itself is simply connected.}
        \label{fig:hypersurface}
    \end{figure}
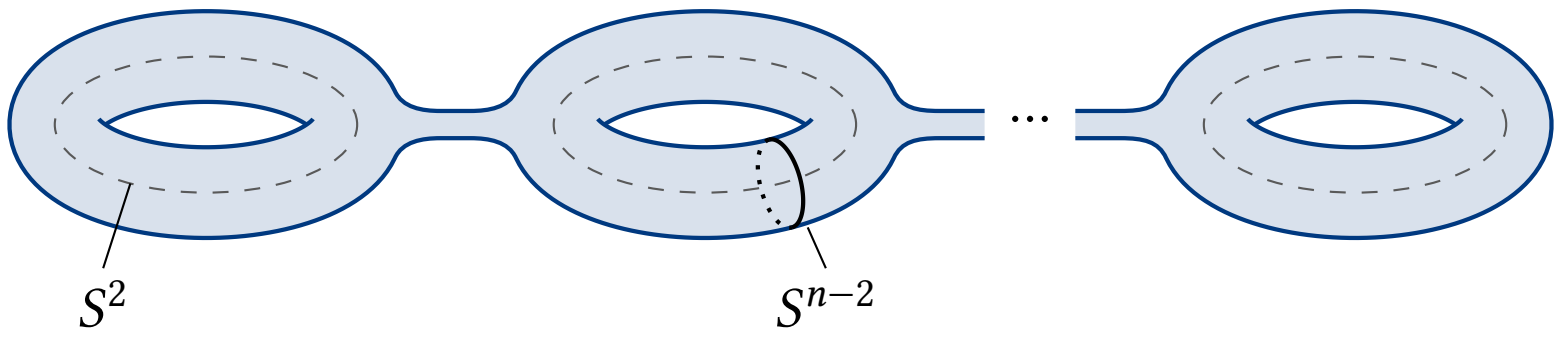

    Let \(g \colon B \to \R^{n+1}\) be the inclusion, \(\nu\) a unit normal field and \(W\) the shape operator of \(B\), so that \(\diff\nu = -\diff g \circ W\).
    By compactness, there is \(\varepsilon > 0\) such that \(\id - \varepsilon W\) is invertible at every point of \(B\).
    We identify \((\R^{n+q})^\ast\) with \(\R^{n+1} \times \R^{q-1}\) through the Euclidean inner product and define
    \[
        f_1 \coloneqq (g, e_1), \quad f_2 \coloneqq (g + \varepsilon\nu, e_1) \quad \text{and} \quad f_i \coloneqq (g, e_{i-1}) \text{ for } 3 \leq i \leq q,
    \]
    where \(e_1, \ldots, e_{q-1}\) is the canonical basis of \(\R^{q-1}\) (see \Cref{fig:parallel}).
    Then \(\diff f_2 = (\diff g \circ (\id - \varepsilon W), 0)\) and \(\diff f_i = (\diff g, 0)\) for \(i \neq 2\), so condition \ref{itm:common-image} of \Cref{dfn:torus-fibred} holds with \(A_b = T_bB \times \Set{0}\).
    The span of \(A_b\) and \(f_1(b), \ldots, f_q(b)\) contains \(f_2(b) - f_1(b) = (\varepsilon\nu(b), 0)\), hence \(\R^{n+1} \times \Set{0}\), and therefore it also contains \((0, e_1), \ldots, (0, e_{q-1})\).
    So it is the whole space, which has dimension \(n+q\), and condition \ref{itm:basis} holds as well.

    \begin{figure}[ht]
        \centering
        \begin{tikzpicture}[
            scale=0.95,
            declare function={
                gx(\t) = 2.2*cos(\t);
                gy(\t) = 1.1*sin(\t) + 0.8*cos(2*\t);
                tx(\t) = -2.2*sin(\t);
                ty(\t) = 1.1*cos(\t) - 1.6*sin(2*\t);
                tl(\t) = sqrt(tx(\t)^2 + ty(\t)^2);
                hx(\t) = gx(\t) + 0.42*ty(\t)/tl(\t);
                hy(\t) = gy(\t) - 0.42*tx(\t)/tl(\t);
            }]
            \coordinate (g) at ({gx(62)}, {gy(62)});
            \coordinate (h) at ({hx(62)}, {hy(62)});
            \coordinate (T) at ({tx(62)/tl(62)}, {ty(62)/tl(62)});
            \coordinate (O) at ($(g) + 2.45*(T)$);
            \draw[gray] ($(g) + 3.6*(T)$) -- ($(g) - 2.3*(T)$);
            \draw[gray] ($(h) + 3.6*(T)$) -- ($(h) - 2.3*(T)$);
            \draw[thick, bleu1] plot[domain=0:357, samples=120, variable=\t, smooth cycle] ({gx(\t)}, {gy(\t)});
            \draw[thick, dashed, darkred] plot[domain=0:357, samples=120, variable=\t, smooth cycle] ({hx(\t)}, {hy(\t)});
            \draw[-{Stealth[length=2mm]}] (g) -- (h);
            \fill (g) circle (1.2pt) node[below right] {\(g(b)\)};
            \fill (h) circle (1.2pt) node[above left, xshift=9pt, yshift=3pt] {\(g(b) + \varepsilon\nu(b)\)};
            \fill (O) circle (1.2pt) node[below] {\(0\)};
            \node[bleu1] at (0.5, -1.35) {\(g\)};
            \node[darkred] at (2.4, -1.6) {\(g + \varepsilon\nu\)};
        \end{tikzpicture}
        \caption{Schematic of the first \(\R^{n+1}\)-components of \(f_1\) and \(f_2\), shown for \(n = 1\). The hypersurfaces \(g\) and \(g + \varepsilon\nu\) have parallel tangent spaces, while \(f_2(b) - f_1(b) = (\varepsilon\nu(b), 0)\) supplies the normal direction. At the marked point, \(g(b)\) lies in \(T_bB\), so condition \ref{itm:basis} would fail for \(q = 1\). For \(q \geq 2\), the extra \(e_1\)-coordinate in \(f_1(b) = (g(b), e_1)\) ensures that \(f_1(b) \notin A_b = T_bB \times \{0\}\).}
        \label{fig:parallel}
    \end{figure}
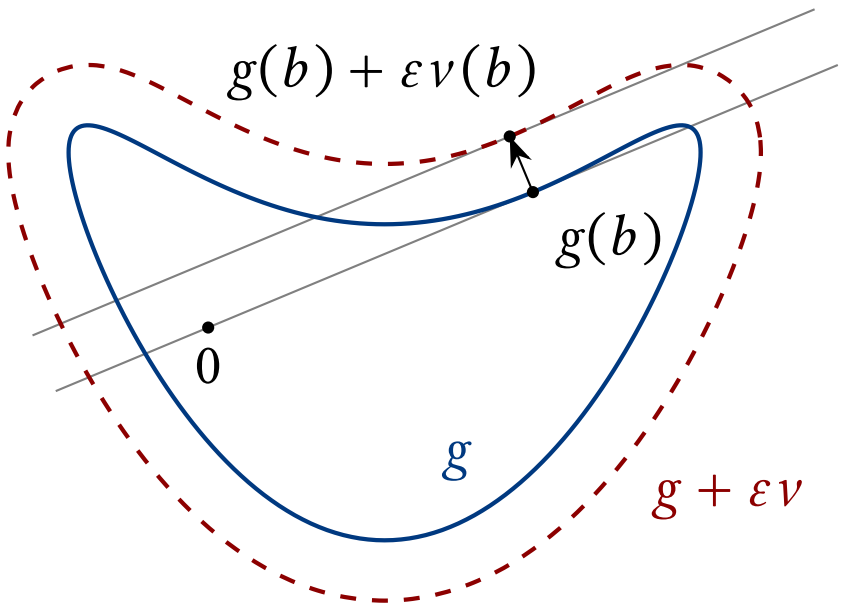

    Principal \(\T^{n+q}\)-bundles over \(B\) are classified by \((n+q)\)-tuples of classes in \(H^2(B; \Z)\), and the total space is simply connected if and only if these classes can be completed to a basis of \(H^2(B; \Z)\) \cite[Section~2.1 and Lemma~2.3]{galaz-garcia_free_2025}.
    Since \(H^2(B; \Z)\) is free of rank at least \(n+q\), there is such a bundle \(\pi \colon M \to B\) with \(M\) simply connected.
    The dimension of \(M\) is \(n + (n+q) = 2n+q\), and by \Cref{thm:torus-fibred} the maps \(b \mapsto f_i(b) \circ L\), for almost every \(L \in \gl(n+q, \R)\), define a \(q\)-contact structure on \(M\) which satisfies the WGWC and whose contact foliation has no compact leaf, as we wanted.
\end{proof}

The hypothesis \(n \geq 4\) can not be weakened for torus-fibred structures with \(q \geq 2\).
Indeed, if \(M\) is simply connected, then so is \(B\), because the fibres of \(\pi\) are connected, and \(b_2(B) \geq n+q\) by \cite[Lemma~2.3]{galaz-garcia_free_2025}.
But a closed simply connected manifold of dimension at most \(3\) has \(b_2 \leq 1\).
Therefore the smallest dimension of a simply connected example of this type is \(10\), with \(n = 4\) and \(q = 2\).

\bibliographystyle{plain}
\bibliography{contact-dynamics}

\end{document}